\documentclass[12pt,a4paper]{article}
\usepackage[a4paper,left=20mm,right=20mm,top=22mm,bottom=20mm]{geometry}
\usepackage[T1]{fontenc}
\usepackage{lmodern,amsmath,amssymb,amsthm}
\usepackage{graphicx,tikz}
\usepackage{cite}
\usepackage[colorlinks=true,linkcolor=black,citecolor=black,urlcolor=black]{hyperref}
\allowdisplaybreaks[1]
\numberwithin{equation}{section}
\newtheorem{theorem}{Theorem}[section]
\newtheorem{lemma}[theorem]{Lemma}
\newtheorem{proposition}[theorem]{Proposition}
\newtheorem{conjecture}[theorem]{Conjecture}
\newtheorem*{claim}{Claim}
\theoremstyle{definition}

\DeclareMathOperator{\pmat}{pm}
\DeclareMathOperator{\perm}{perm}
\title{\bfseries The maximum number of perfect matchings of 3-connected cubic graphs}
\author{Wei Li\textsuperscript{a,}\thanks{Corresponding author. E-mail address: liw@nwpu.edu.cn (W. Li)},\quad Wuyang Sun\textsuperscript{b},\quad Qing Cui\textsuperscript{c,}\thanks{Qing Cui was supported by the National Natural Science Foundation of China (No.~12171239).}\\[.4em]
{\small\textsuperscript{a} School of Mathematics and Statistics, Northwestern Polytechnical University}\\
{\small Xi'an, Shaanxi 710129, China}\\
{\small\textsuperscript{b} School of Mathematics and Statistics, Shandong University}\\
{\small Weihai, Shandong 264209, China}\\
{\small\textsuperscript{c} School of Mathematics, Nanjing University of Aeronautics and Astronautics}\\
{\small Nanjing, Jiangsu 210016, China}}
\date{}
\hypersetup{pdftitle={The maximum number of perfect matchings of 3-connected cubic graphs},pdfauthor={Wei Li, Wuyang Sun, and Qing Cui}}
\makeatletter
\renewcommand{\@maketitle}{%
  \newpage\null\vspace*{-15pt}%
  \begin{center}%
    {\LARGE \@title\par}%
    \vskip 1.1em%
    {\large\begin{tabular}[t]{c}\@author\end{tabular}\par}%
  \end{center}%
  \vskip .3em}
\makeatother
\renewenvironment{abstract}{%
  \par\small
  {\centering\bfseries Abstract\par}\nobreak\smallskip
  \noindent\ignorespaces
}{\par\medskip}
\begin{document}
\maketitle
\begin{abstract}
Counting the perfect matchings of a graph is a classical problem in enumerative combinatorics. In the
unweighted dimer model of statistical mechanics, this count is precisely the partition function. A connected
regular graph of degree less than three has at most two perfect matchings, whereas for connected cubic
graphs the number can grow exponentially with the number of vertices. Horak and Kim~[\emph{J. Graph Theory}~99 (2022) 671--690] determined the maximum
number of perfect matchings in a simple connected cubic graph on $2n$ vertices. For $n\geq 7$, this maximum
is $4F_{n-1}$, where $F_k$ denotes the $k$th Fibonacci number. The unique graph attaining this bound has a
2-vertex cut, so the maximum is strictly smaller when the graph is required to be 3-connected. We prove
the conjecture of Horak and Kim that, for every $n\geq 3$, a simple 3-connected cubic graph $G$ on $2n$
vertices has at most $F_n+2F_{n-1}+2$ perfect matchings. For even $n$, equality holds precisely when $G$
is isomorphic to the circular ladder. For odd $n$, it holds precisely when $G$ is isomorphic to the
M\"obius ladder. We further show that if $G$ is nonbipartite, the sharp upper bound is the $n$th Lucas
number $L_n=F_n+2F_{n-1}$. In this case, the unique extremal graph is the M\"obius ladder when $n$ is even
and the circular ladder when $n$ is odd.

\end{abstract}


\section{Introduction}\label{sec:intro}

All graphs considered in this paper, unless stated otherwise, are finite, undirected, and simple. A \emph{matching} in a
graph is a set of pairwise vertex-disjoint edges, and a \emph{perfect matching} is a matching incident
with every vertex. A graph is \emph{cubic} if every vertex has degree exactly three. A fundamental property of cubic
graphs is that the complement of a perfect matching forms a spanning $2$-regular subgraph, or \emph{$2$-factor}, and vice
versa; consequently, the counts of perfect matchings and $2$-factors coincide. We denote the set of perfect
matchings of a graph $G$ by $\mathcal M(G)$ and define $\pmat(G):=|\mathcal M(G)|$, with the convention that
$\pmat(\emptyset)=1$. A graph is \emph{$k$-connected} if it has at least $k+1$ vertices and remains connected
after deletion of fewer than $k$ vertices. We write $\delta(G)$ and $\Delta(G)$ for the \emph{minimum degree}
and \emph{maximum degree} of $G$, respectively.

Matching theory is one of the classical branches of graph theory. The study of perfect matchings in regular graphs was
initiated by Petersen's theorem in 1891, while Tutte's theorem \cite{Petersen,Tutte} in 1947 provided the
fundamental existence criterion for arbitrary graphs. Counting perfect matchings in bipartite graphs can be
expressed as a permanent problem. This connection led to the celebrated Minc--Br\`egman upper bound on the
permanent in the 1960s and 1970s \cite{Bregman,Minc}, as well as lower bounds for regular bipartite graphs
established by Voorhoeve and Schrijver \cite{Schrijver,Voorhoeve} in the late 1970s. Furthermore, perfect matchings
naturally appear as dimer configurations in statistical mechanics; for planar graphs, the Pfaffian methods
originating with Kasteleyn \cite{Kasteleyn} in the 1960s provide exact counting techniques. More recent work has
focused on developing enumerative bounds for regular graphs \cite{FriedlandKropMarkstrom}, planar cubic graphs
\cite{ChudnovskySeymour}, and bridgeless or highly connected cubic graphs. Esperet et al.\ \cite{EsperetEtAl}
proved in 2011 that every $2$-connected cubic graph possesses exponentially many perfect matchings, thereby
confirming a long-standing conjecture by Lov\'asz and Plummer \cite{LovaszPlummer}.

The corresponding extremal upper-bound problem depends crucially on graph connectivity. In 2008, Alon and Friedland
proved that a simple graph with degree sequence $d_1,\ldots,d_{2n}$ has at most $\prod_i(d_i!)^{1/(2d_i)}$ perfect
matchings. For cubic graphs, this yields
\[
\pmat(G)\leq 6^{n/3},
\]
with equality holding exactly for disjoint unions of copies of $K_{3,3}$ \cite{AlonFriedland}. For $n>3$, equality
can occur only in a disconnected graph. By imposing connectivity, Galbiati determined the sharp maximum for
connected cubic multigraphs \cite{Galbiati}.

Let $F_k$ denote the $k$th \emph{Fibonacci number}, with $F_0=0$, $F_1=1$, and $F_k=F_{k-1}+F_{k-2}$ for $k\geq2$.
The \emph{Lucas numbers} are given by $L_0=2$ and $L_k=F_{k-1}+F_{k+1}$ for $k\geq1$.
Horak and Kim obtained the following bound for simple connected cubic graphs in terms of Fibonacci numbers.

\begin{theorem}[{\cite{HorakKim}}]\label{res:1.1}
Let $G$ be a simple connected cubic graph on $2n$ vertices, where $n\geq2$. Then
\[
\pmat(G)\leq m_n,
\]
where $m_2=3$, $m_3=6$, $m_4=9$, $m_5=13$, $m_n=4F_{n-1}$ for $n\geq6$.
\end{theorem}

Horak and Kim~\cite{HorakKim} also characterized the extremal graphs for Theorem~\ref{res:1.1}.
For $n\geq7$, the unique extremal graph is not $3$-connected. For $3$-connected cubic graphs, they
conjectured that one of two ladders is extremal.
For $n\geq3$, the \emph{circular ladder} $CL_n$ is obtained by joining corresponding vertices of two disjoint
$n$-cycles in cyclic order. The \emph{M\"obius ladder} $ML_n$ is obtained by joining each pair of antipodal
vertices of a $2n$-cycle.

\begin{conjecture}[{\cite{HorakKim}}]\label{conj:horak-kim}
Let $G$ be a simple $3$-connected cubic graph on $2n$ vertices, where $n\geq3$. Then $\pmat(G)\leq L_n+2$,
with equality if and only if $G\cong CL_n$ for even $n$ or $G\cong ML_n$ for odd $n$.
\end{conjecture}

Horak and Kim verified the conjecture for $n\leq9$ by computer search. Our first main result proves it for all $n\geq3$.

\begin{theorem}\label{res:1.2}
Let $G$ be a simple $3$-connected cubic graph on $2n$ vertices, where $n\geq3$. Then
\[
\pmat(G)\leq L_n+2.
\]
Equality holds if and only if $G\cong CL_n$ when $n$ is even, or $G\cong ML_n$ when $n$ is odd.
\end{theorem}

The circular ladder is bipartite precisely when $n$ is even, and the M\"obius ladder
is bipartite precisely when $n$ is odd. We also determine the sharp bound and the extremal graphs in the
nonbipartite case.

\begin{theorem}\label{res:1.3}
Let $G$ be a simple $3$-connected nonbipartite cubic graph on $2n$ vertices, where $n\geq3$. Then
\[
\pmat(G)\leq L_n.
\]
Equality holds if and only if $G\cong ML_n$ when $n$ is even, or $G\cong CL_n$ when $n$ is odd.
\end{theorem}

The rest of the paper is organized as follows. Section~\ref{sec:preliminaries} collects the permanent
inequalities and structural results on edge cuts and ladders used in the proofs. Section~\ref{sec:bipartite} proves Theorem~\ref{res:1.2}
for bipartite graphs by induction on their order, using reductions along edge cuts and the structure
of ladders. Section~4 deals with the nonbipartite case. We obtain the bound $L_n$ by applying the
estimates from Section~\ref{sec:bipartite} to the bipartite double covers and characterize equality
by recovering the extremal graphs from their covers. This proves Theorem~\ref{res:1.3} and completes
the proof of Theorem~\ref{res:1.2}.

\section{Preliminaries}\label{sec:preliminaries}

In this section, we introduce the notation and recall the results on permanents, Fibonacci and Lucas numbers, and
ladder structures needed in the sequel. We also establish general properties of edge cuts, including degree
balance, matching factorization, and connectivity under contraction. Section~3 uses these results to bound
the number of perfect matchings in $3$-connected cubic bipartite graphs. In Section~4, we use the edge-cut
results to show that the bipartite double cover of a $3$-connected nonbipartite cubic graph is $3$-connected.

For a matrix $A=(a_{ij})_{n\times n}$, we use $\perm(A)$ to denote the \emph{permanent} of $A$, which is defined as
\[
\perm(A)=\sum_{\sigma\in\Gamma_n}\prod_{i=1}^n a_{i\sigma(i)},
\]
where $\Gamma_n$ denotes the set of all permutations of $\{1,2,\ldots,n\}$. A bipartite graph is
\emph{balanced} if its two bipartition classes have the same size. For a bipartite graph $H$ with
bipartition $(U,V)$, its \emph{biadjacency matrix} $B=(b_{uv})$ has rows indexed by $U$ and columns
by $V$, with $b_{uv}=1$ if $uv\in E(H)$ and $b_{uv}=0$ otherwise. If $H$ is balanced, then
\[
\pmat(H)=\perm(B).
\]
We shall use two inequalities for permanents. The first is Br\`egman's inequality, which confirms Minc's conjecture
\cite{Bregman,Minc}.

\begin{theorem}[{\cite{Bregman,Minc}}]\label{res:2.1}
Let $B=(b_{ij})$ be an $m\times m$ zero-one matrix with row sums $r_1,\ldots,r_m$. Then
\begin{equation}\label{eq:2.1}
\perm(B)\leq\prod_{i=1}^m(r_i!)^{1/r_i},
\end{equation}
with the usual convention that $\perm(B)=0$ if some $r_i=0$.
\end{theorem}

We shall also use the following bound for permanents of sparse zero-one matrices.

\begin{theorem}[{\cite{ABW}}]\label{res:2.2}
Let $H$ be a balanced bipartite graph with $2s$ vertices, $s+k$ edges and no $4$-cycle. Then
\begin{equation}\label{eq:2.2}
\pmat(H)=\perm(B)\leq 2^{k/3},
\end{equation}
where $B$ is the biadjacency matrix of $H$.
\end{theorem}

The following identities for Fibonacci and Lucas numbers are consequences of the defining recurrence.
For convenience, we write $A_k:=L_k+2=F_k+2F_{k-1}+2$ for $k\geq1$ in what follows.

\begin{lemma}\label{res:2.3}
For all indices for which the expressions are defined,
\begin{align}
L_k&=F_k+2F_{k-1},\label{eq:2.3}\\
L_{r+s-1}&=F_rL_s+F_{r-1}L_{s-1},\label{eq:2.4}\\
L_{2r}&=L_r^2-2(-1)^r,\label{eq:2.5}\\
A_k&=4F_{k-2}+3F_{k-3}+2\quad(k\geq3).\label{eq:2.6}
\end{align}
Moreover, for $j\geq5$,
\begin{equation}\label{eq:2.7}
5F_{j+1}-8F_j=F_{j-5}\geq0.
\end{equation}
\end{lemma}
\begin{proof}
The first identity follows from $L_k=F_{k-1}+F_{k+1}$ and the Fibonacci recurrence. Formula \eqref{eq:2.4} holds
for $r=1,2$ and follows in general by induction on $r$.
By Binet's formula, $L_r=\phi^r+\psi^r$, where $\phi=(1+\sqrt5)/2$ and $\psi=(1-\sqrt5)/2$ satisfy $\phi\psi=-1$. Hence
\[
L_r^2=\phi^{2r}+\psi^{2r}+2(\phi\psi)^r=L_{2r}+2(-1)^r,
\]
which gives \eqref{eq:2.5}.

For \eqref{eq:2.6}, the Fibonacci recurrence gives
\[
\begin{aligned}
A_k&=F_k+2F_{k-1}+2\\
&=3F_{k-1}+F_{k-2}+2\\
&=4F_{k-2}+3F_{k-3}+2.
\end{aligned}
\]
Finally, as functions of $j$, both $5F_{j+1}-8F_j$ and $F_{j-5}$ satisfy the Fibonacci recurrence and have values
$0$ and $1$ at $j=5$ and $j=6$, respectively. Hence they are equal for all $j\geq5$. Since $F_{j-5}\geq0$, this
proves \eqref{eq:2.7}.
\end{proof}

\begin{theorem}[{\cite{GroshausEtAl}}]\label{res:2.4}
Let $H$ be a connected graph with at least six vertices and $\Delta(H)=3$ in which every edge belongs
to an induced $4$-cycle. Then $H$ is a subgraph, not necessarily induced, of a circular ladder or a
M\"obius ladder.
\end{theorem}

For $X\subseteq V(G)$, let $\bar X:=V(G)\setminus X$. We write $G[X]$ for the subgraph induced by $X$
and $G-X$ for $G[\bar X]$. The set of edges with one endvertex in $X$ and the other in $\bar X$ is
\[
C_G(X):=\{uv\in E(G):u\in X,\ v\in\bar X\}.
\]
When $X$ is nonempty and proper, we call $C_G(X)$ the \emph{edge cut} with \emph{shores} $X$ and $\bar X$. An edge cut is \emph{trivial} if one
shore consists of a single vertex, and \emph{nontrivial} otherwise. A \emph{$3$-edge cut} has size three.

\begin{lemma}\label{res:2.5}
Let $G$ be a cubic graph and $G[X]$ a bipartite induced subgraph with bipartition $(A,B)$. If $d_A$ and $d_B$ are
the numbers of edges of $C_G(X)$ incident with $A$ and $B$, respectively, then
\[
3(|A|-|B|)=d_A-d_B.
\]
Moreover, the following statements hold.
\begin{enumerate}
\renewcommand{\labelenumi}{(\roman{enumi})}
\item If $|C_G(X)|=3$, all three edges of $C_G(X)$ are incident with the same bipartition class of $G[X]$.
\item If $|C_G(X)|=4$, then $d_A=d_B=2$ and $|A|=|B|$.
\end{enumerate}
\end{lemma}
\begin{proof}
Counting the edges of $G[X]$ at the two classes gives $3|A|-d_A=3|B|-d_B$. With $k=d_A+d_B$, we obtain
$3(|A|-|B|)=2d_A-k$. If $k=3$, divisibility by three forces $d_A\in\{0,3\}$. If $k=4$, it forces $d_A=2$, and hence
$d_B=2$ and $|A|=|B|$.
\end{proof}

\begin{lemma}\label{res:2.6}
Let $X\subseteq V(G)$ and let $I$ range over all matchings contained in $C_G(X)$. Denote by $X_I$ and $\bar X_I$
the sets of endvertices of $I$ in $X$ and $\bar X$, respectively. Then
\[
\mathrm{pm}(G)=\sum_I \mathrm{pm}(G[X]-X_I)\mathrm{pm}(G[\bar X]-\bar X_I).
\]
\end{lemma}
\begin{proof}
For a fixed $I$, the perfect matchings $M$ of $G$ satisfying $M\cap C_G(X)=I$ are in bijection with pairs of
perfect matchings of $G[X]-X_I$ and $G[\bar X]-\bar X_I$, by restriction and union with $I$. Summing over $I$ gives
the formula.
\end{proof}
\medskip

The \emph{vertex connectivity} (or simply \emph{connectivity}) $\kappa(G)$ is the minimum cardinality of a vertex set $S$ such
that $G-S$ is disconnected or has only one vertex; such a set is a \emph{vertex cut}. The \emph{edge connectivity} $\lambda(G)$
of a connected graph $G$ is the minimum size of an edge cut. We say that $G$ is \emph{$k$-edge-connected}
if $\lambda(G)\geq k$. A cubic graph is \emph{essentially $4$-edge-connected} if it is $3$-edge-connected
and has no nontrivial $3$-edge cut.

\begin{lemma}\label{res:2.7}
Let $G$ be a simple 3-edge-connected cubic graph and $X$ a nonempty proper subset of $V(G)$.
\begin{enumerate}
\renewcommand{\labelenumi}{(\roman{enumi})}
\item If $|C_G(X)|\leq 5$, both shores induce connected subgraphs.
\item If $C_G(X)$ is a nontrivial 3-edge cut, it is a matching.
\item If $|C_G(X)|=3$, contracting either shore to a single vertex and deleting loops yields a 3-edge-connected cubic graph.
\end{enumerate}
\end{lemma}
\begin{proof}
If a shore has at least two components, each has an edge cut of size at least three, so the cut has size at least
six. For (ii), if two cut edges are incident with $v\in X$, then $X-\{v\}$ is nonempty and $|C_G(X-\{v\})|\leq
3+3-4=2$, a contradiction. The same holds on the opposite shore. For (iii), the contracted vertex has degree three,
and every cut of the contracted graph corresponds to a cut of the same size in $G$.
\end{proof}

\begin{lemma}\label{res:2.8}
A simple cubic graph is $3$-connected if and only if it is $3$-edge-connected.
\end{lemma}
\begin{proof}
The forward implication follows from the standard inequality $\kappa(G)\leq\lambda(G)\leq\delta(G)=3$. Conversely,
suppose that $G$ is $3$-edge-connected but not $3$-connected. Since $G$ is simple and cubic, it has at least four
vertices. Thus, there exists a vertex cut $S$ with $1\leq|S|\leq2$.

Let $H_1,\ldots,H_k$ be the components of $G-S$, where $k\geq2$. By the $3$-edge-connectivity of $G$,
$|C_G(V(H_i))|\geq3$ for each $i$. Since every edge leaving a component meets $S$, cubicity gives
\[
3k\leq\sum_{i=1}^k|C_G(V(H_i))|
=3|S|-2|E(G[S])|\leq6.
\]
Consequently, $|S|=2$, $k=2$, and $|C_G(V(H_i))|=3$ for each $i$. Neither component consists of a single vertex,
since a vertex in a simple cubic graph has three distinct neighbors, whereas $|S|=2$. The two cuts are therefore
nontrivial. By Lemma~\ref{res:2.7}(ii), each is a matching, contradicting the fact that all three cut edges have
their endvertices outside the component in the two-element set $S$. Hence $G$ is $3$-connected.
\end{proof}

We refer to circular and M\"obius ladders collectively as \emph{closed ladders}. In $CL_n$, let
$x_1x_2\cdots x_nx_1$ and $y_1y_2\cdots y_ny_1$ be the two cycles, with $x_iy_i$ joining corresponding
vertices for $1\leq i\leq n$. In $ML_n$, let $z_1z_2\cdots z_{2n}z_1$ be the cycle, with $z_i z_{i+n}$
joining antipodal vertices for $1\leq i\leq n$. In either ladder the added edges are the \emph{rungs},
and the cycle edges are the \emph{non-rung edges}. Two rungs are consecutive if their indices are
successive in the cyclic order $1,\ldots,n,1$.

For $r\geq1$, the \emph{open ladder} $\mathcal L_r$ has vertices $x_i,y_i$ for $1\leq i\leq r$, rungs $x_iy_i$,
and non-rung edges $x_ix_{i+1},y_iy_{i+1}$ for $1\leq i<r$. The two endvertices of rung $i$ form
the $i$th \emph{column}. For $r\geq2$, the four \emph{corners} are $x_1,y_1,x_r,y_r$.

\begin{lemma}\label{res:2.9}
Let $H$ be a circular ladder $CL_m$, where $m\geq3$ and $m\neq4$, or a M\"obius ladder $ML_m$, where $m\geq4$. Then
the following statements hold.
\begin{enumerate}
\renewcommand{\labelenumi}{(\roman{enumi})}
\item Every $4$-cycle of $H$ consists of two consecutive rungs and the two non-rung edges joining them.
\item Every rung belongs to exactly two $4$-cycles, and every non-rung edge belongs to exactly one $4$-cycle.
\item Every connected proper union of $4$-cycles of $H$ is an open ladder.
\end{enumerate}
\end{lemma}
\begin{proof}
In $CL_m$, a $4$-cycle without a rung would lie in one of the two cycles formed by the non-rung edges, each of length $m\neq4$. A $4$-cycle with a rung must
use exactly two rungs, and they are consecutive. In $ML_m$, the non-rung edges form a Hamiltonian cycle of
length $2m$. This cycle contains no $4$-cycle. Since $m\geq4$, the endvertices of a rung cannot be joined by
a path of length three on the Hamiltonian cycle. Thus, a $4$-cycle uses at least two rungs. Since the rungs form a matching, it uses exactly two, and its other two
edges force them to be consecutive. This proves (i), and (ii) follows directly.

The $4$-cycles are consequently arranged in a cyclic sequence, with consecutive $4$-cycles sharing a rung and
nonconsecutive $4$-cycles disjoint. A connected proper union consists of a consecutive sequence of $4$-cycles, forming an
open ladder. This proves (iii).
\end{proof}

\section{The Bipartite Case}\label{sec:bipartite}

In this section, we show that a simple $3$-connected cubic bipartite graph on $2n$ vertices has at most
$A_n$ perfect matchings, and we characterize the graphs attaining this bound. For even $n\geq10$, we also prove
a stronger bound, used in Section~4, for graphs other than $CL_n$.

\subsection{Nontrivial 3-edge cuts}
We first exclude graphs with a nontrivial $3$-edge cut.

\begin{lemma}\label{res:3.1}
Let $G=(U,V;E)$ be a simple $3$-connected cubic bipartite graph on $2n$ vertices, and let
\[
C_G(X)=\{x_1y_1,x_2y_2,x_3y_3\},\quad x_i\in X,
\]
which is a nontrivial $3$-edge cut. Then the following statements hold.
\begin{enumerate}
\renewcommand{\labelenumi}{(\alph{enumi})}
\item The three cut edges form a matching. Equivalently, the six vertices $x_1,x_2,x_3,y_1,y_2,y_3$ are pairwise distinct.
\item The three vertices $x_1,x_2,x_3$ lie in one bipartition class. The three vertices $y_1,y_2,y_3$ lie in the
other class on the opposite shore.
\item Every perfect matching of $G$ uses exactly one edge of $C_G(X)$.
\item Let $G_X$ and $G_{\bar X}$ be the graphs obtained from $G$ by contracting $\bar X$ to a new \emph{root} $r_X$ and
$X$ to a new root $r_{\bar X}$, respectively, and deleting loops. These are smaller simple $3$-connected cubic
bipartite graphs.

If $|V(G_X)|=2a$ and $|V(G_{\bar X})|=2b$, then
\begin{equation}\label{eq:3.1}
n=a+b-1.
\end{equation}
Let $\alpha_i$ be the number of perfect matchings of $G_X$ using $r_Xx_i$, and $\beta_i$ be the number of perfect
matchings of $G_{\bar X}$ using $r_{\bar X}y_i$. We call $(\alpha_1,\alpha_2,\alpha_3)$ and $(\beta_1,\beta_2,\beta_3)$ the \emph{root-edge count vectors} of the two contractions. Then
\begin{equation}\label{eq:3.2}
\pmat(G)=\alpha_1\beta_1+\alpha_2\beta_2+\alpha_3\beta_3.
\end{equation}
\end{enumerate}
\end{lemma}
\begin{proof}
For (a), Lemmas~\ref{res:2.7}(ii) and~\ref{res:2.8} imply that $C_G(X)$ is a matching. By Lemma~\ref{res:2.5}(i),
the vertices $x_1,x_2,x_3$ lie in the same bipartition class of $G[X]$, and the vertices $y_1,y_2,y_3$ lie in the
opposite class of $G[\overline X]$. This proves (b).

Let $U_X=U\cap X$ and $V_X=V\cap X$. Interchanging the classes if necessary, assume that $x_1,x_2,x_3\in U_X$. By
Lemma~\ref{res:2.5},
\begin{equation}\label{eq:3.3}
3(|U_X|-|V_X|)=3.
\end{equation}
In any perfect matching all vertices of $V_X$ must be matched within $X$, since no cut edge meets $V_X$. Therefore
exactly one vertex of $U_X$ is matched across the cut, proving (c).

For (d), the two contractions are simple, cubic and bipartite by (a) and (b). They are $3$-edge-connected by
Lemma~\ref{res:2.7}(iii). Thus, by Lemma~\ref{res:2.8}, they are $3$-connected. Both shores contain more than one vertex,
so the contractions are smaller than $G$. Counting vertices gives $2n=2a+2b-2$, proving \eqref{eq:3.1}. Since a
simple cubic bipartite graph has at least six vertices, $a,b\geq3$.
Finally, by (c), each perfect matching uses exactly one cut edge $x_i y_i$. The two factors in Lemma~\ref{res:2.6}
for $I=\{x_i y_i\}$ are precisely $\alpha_i$ and $\beta_i$, obtained by deleting the corresponding roots and their
matched endvertices. Summing over $i$ gives \eqref{eq:3.2}.
\end{proof}

\begin{figure}[!t]
\centering
\begin{tikzpicture}[x=0.85cm,y=0.85cm,line width=0.65pt,every node/.style={font=\small},v/.style={circle,fill=black,inner sep=1.6pt},shore/.style={draw=gray,line width=0.45pt,rounded corners=12pt,minimum width=2.0cm,minimum height=2.8cm}]
\node[shore] (A) at (1.3,1.35) {};
\node[shore] (B) at (5.1,1.35) {};
\node at (0.9,1.35) {$G[X]$};
\node at (5.5,1.35) {$G[\bar X]$};
\foreach \i/\yy in {1/2.25,2/1.35,3/0.45}{
 \node[v,label={[font=\scriptsize]above left:$x_\i$}] (x\i) at (2.3,\yy) {};
 \node[v,label={[font=\scriptsize]above right:$y_\i$}] (y\i) at (4.1,\yy) {};
 \draw[dashed] (x\i)--(y\i);
}
\node at (3.2,2.95) {$C_G(X)$};
\node at (3.2,-0.9) {$(a)\ G$};
\draw[->] (6.4,1.35)--(7.55,1.35);
\node[shore] at (9.1,1.35) {};
\node[shore] at (14.0,1.35) {};
\node at (8.65,1.35) {$G[X]$};
\node at (14.45,1.35) {$G[\bar X]$};
\node[v,label=above:$r_X$] (rx) at (11,1.35) {};
\node[v,label=above:$r_{\bar X}$] (ry) at (12.1,1.35) {};
\foreach \i/\yy in {1/2.25,2/1.35,3/0.45}{
 \node[v,label={[font=\scriptsize]above left:$x_\i$}] (u\i) at (10.1,\yy) {};
 \node[v,label={[font=\scriptsize]above right:$y_\i$}] (v\i) at (13.0,\yy) {};
 \draw (u\i)--(rx);
 \draw (ry)--(v\i);
}
\node at (9.7,-0.9) {$(b)\ G_X$};
\node at (13.4,-0.9) {$(c)\ G_{\bar X}$};
\end{tikzpicture}
\caption{Decomposition along a nontrivial $3$-edge cut.}
\label{fig:1}
\end{figure}
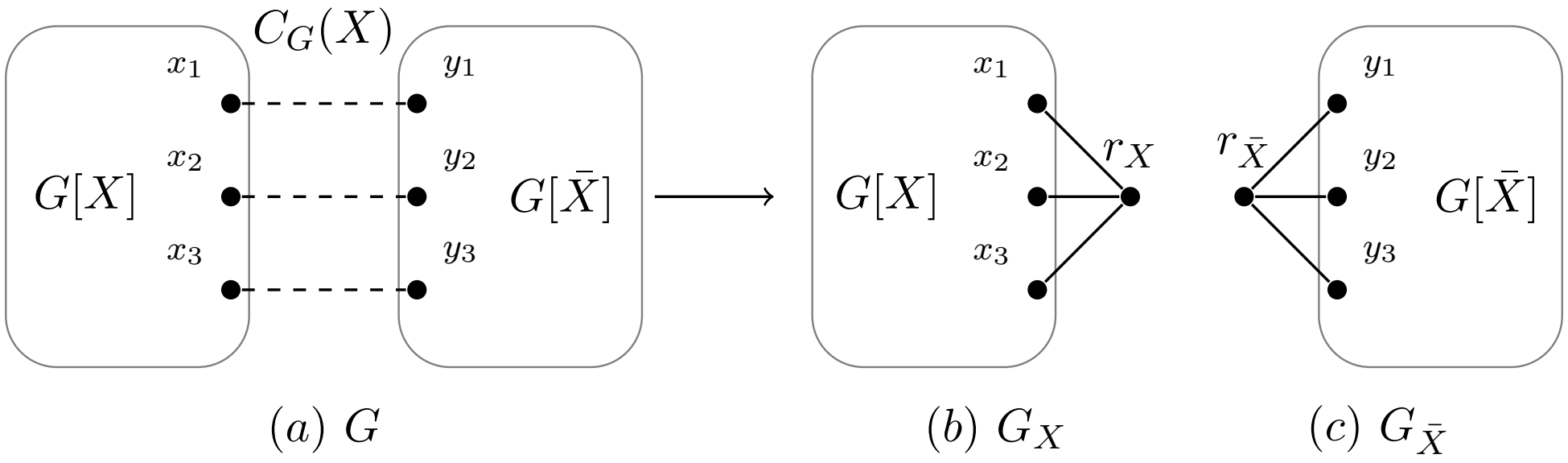

\newpage
Figure~\ref{fig:1} illustrates the decomposition in Lemma~\ref{res:3.1}, with the cut edges drawn dashed.
The factorization in Lemma~\ref{res:3.1} reduces the problem to controlling the numbers of perfect matchings
containing individual root edges in the two smaller graphs. We now establish the local bounds needed for this
purpose.

For an edge $e$ of a graph $G$, we use $\pmat_e(G)$ to denote the number of perfect matchings in $G$ containing
$e$. The constant $c_s$ is defined as
\begin{equation}\label{eq:3.4}
c_s=\begin{cases}
2,&s=3,\\
3,&s=4,\\
6,&s=5,\\
10,&s=6,\\
4F_{s-2},&s\geq7.
\end{cases}
\end{equation}
\begin{lemma}\label{res:3.2}
Let $H$ be a simple $3$-connected cubic bipartite graph on $2s$ vertices ($s\geq3$), and let $e$ be an edge of $H$. Then
\begin{equation}\label{eq:3.5}
\pmat_e(H)\leq c_s.
\end{equation}
\end{lemma}
\begin{proof}
Let $e=uv$ and $R=H-\{u,v\}$. Restriction gives a bijection between perfect matchings of $H$ containing $e$ and
perfect matchings of $R$, so
\begin{equation}\label{eq:3.6}
\pmat_e(H)=\pmat(R).
\end{equation}
In each bipartition class of $R$, exactly two vertices have degree two and all other vertices have degree three.
Applying Theorem~\ref{res:2.1} to the biadjacency matrix of $R$ yields
\begin{equation}\label{eq:3.7}
\pmat_e(H)\leq 2\cdot 6^{(s-3)/3}.
\end{equation}
For $s=3,4,5$, integrality gives the bounds $2,3,6$, respectively. For $s=6$, the row-sum and column-sum multisets
of the biadjacency matrix of $R$ are both $\{2,2,3,3,3\}$. Also, $R$ is connected by the $3$-connectivity of $H$.
We use the following claim.

\medskip
\begin{claim}
Let $B$ be a $5\times5$ zero-one matrix whose row-sum and column-sum multisets are both $\{2,2,3,3,3\}$. If the
bipartite graph represented by $B$ is connected, then $\operatorname{perm}(B)\leq10$.
\end{claim}
\begin{proof}
Let $S_1$ and $S_2$ be the sets of column indices with entry $1$ in the two rows of sum two, respectively.
Expanding the permanent along these rows expresses
$\operatorname{perm}(B)$ as a sum of permanents of $3\times3$ residual matrices, one for each choice of distinct
columns from $S_1$ and $S_2$. A residual column of sum at most $d$ gives an upper bound $2d$ on its permanent by
expansion along that column. We distinguish three cases.

If $S_1=S_2$, the two choices leave the same residual matrix $J$. This matrix has a zero entry, since otherwise row
and column permutations would transform $B$ into $J_2\oplus J_3$, where $J_k$ is the $k\times k$ all-ones matrix,
contradicting connectedness. Hence $\operatorname{perm}(B)\leq2(3!-2!)=8$.

If $|S_1\cap S_2|=1$, we may take $S_1=\{1,2\}$ and $S_2=\{1,3\}$. The three residual column sets are $\{2,4,5\}$,
$\{3,4,5\}$ and $\{1,4,5\}$. In the remaining three rows, columns 2 and 3 have sums at most two and column 1 has
sum at most one. Thus, their permanents are bounded by $4,4,2$, respectively.

If $S_1\cap S_2=\emptyset$, we may take $S_1=\{1,2\}$ and $S_2=\{3,4\}$. Let $d_j$ be the sum of column $j$ in the
remaining three rows. Then $\sum_{j=1}^5 d_j=9$, $d_1,\ldots,d_4\in\{1,2\}$ and $d_5\in\{2,3\}$. Each of the four
residual matrices contains column 5 and one column from each pair $\{1,2\},\{3,4\}$.

If $d_5=2$, every residual column sum is at most two, and Theorem~\ref{res:2.1} applied to the transpose, together
with integrality, bounds each residual permanent by two. If $d_5=3$, exactly two of $d_1,\ldots,d_4$ equal one.
When both belong to the same pair, every residual column-sum multiset is $(1,2,3)$, so Theorem~\ref{res:2.1} gives
a bound of two on each permanent. Otherwise, the four column-sum multisets and their bounds from
Theorem~\ref{res:2.1} are
\[
\begin{array}{c|cccc}
\text{column-sum multiset}&(1,1,3)&(1,2,3)&(1,2,3)&(2,2,3)\\ \hline
\text{permanent at most}&1&2&2&3.
\end{array}
\]
In either subcase, the sum of the four residual permanents is at most eight.

The three cases give the following bounds:
\[
\begin{array}{c|ccc}
|S_1\cap S_2| & 0&1&2\\ \hline
\operatorname{perm}(B)\text{ at most}&8&10&8.
\end{array}
\]
Thus, $\operatorname{perm}(B)\leq10$.
\end{proof}

Applying the claim to the biadjacency matrix of $R$ gives $\pmat_e(H)\leq10$ when $s=6$.
Assume henceforth that $s\geq7$. Write $N_H(w)$ for the set of neighbors of $w$ in $H$. Let
\[
N_H(u)-\{v\}=\{a,b\},\qquad N_H(v)-\{u\}=\{c,d\}.
\]
Since $H$ is simple and bipartite, $u,v,a,b,c,d$ are pairwise distinct. The vertices $a,b,c,d$ have degree two in
$R$, and all other vertices have degree three. There are two bipartite pairings,
\[
P_1=\{ac,bd\},\qquad P_2=\{ad,bc\}.
\]
If one pairing, say $P_1$, consists entirely of non-edges of $H$, then the graph $J=R+ac+bd$, obtained by adding $ac$ and $bd$ to $R$, is a simple connected cubic
bipartite graph on $2(s-1)$ vertices. Every perfect matching of $R$ is also a perfect matching of $J$. By
Theorem~\ref{res:1.1},
\[
\pmat_e(H)=\pmat(R)\leq\pmat(J)\leq m_{s-1}=4F_{s-2}=c_s.
\]

Suppose now that neither pairing consists entirely of non-edges of $H$. The bipartite graph formed by the
non-edges of $H$ between $\{a,b\}$ and $\{c,d\}$ then has no perfect matching. By Hall's theorem, one of its
vertices is isolated, so that vertex is adjacent in $H$ to both vertices of the opposite class.
Relabeling the vertices, and interchanging $u$ and $v$ if necessary, suppose $ac,ad\in E(H)$. Then
$S=\{u,v,a,c,d\}$ induces a $K_{3,2}$ with bipartition $(\{u,c,d\},\{v,a\})$, and
\[
C_H(S)=\{ub,cc',dd'\},
\]
where $c'$ and $d'$ are the third neighbors of $c$ and $d$, respectively. As $s\geq7$, this is a nontrivial
$3$-edge cut. By Lemma~\ref{res:3.1}(a), the external endvertices $b,c',d'$ are pairwise distinct. Let $H'$ be
obtained from $H[\overline S]$ by adding a new vertex adjacent to $b,c',d'$. By Lemma~\ref{res:3.1}(d), $H'$ is a
simple $3$-connected cubic bipartite graph on $2(s-2)$ vertices.

Consider a perfect matching of $H$ containing $uv$. It cannot use $ub$, and it must match $a$ to one of $c,d$ and
use the cut edge incident with the other. For each such choice, the matching on the $S$-shore is uniquely
determined. By Lemma~\ref{res:2.6}, restriction to the opposite shore and addition of the corresponding root edge
therefore gives an injection into the perfect matchings of $H'$. Consequently,
\[
\pmat_e(H)\leq\pmat(H')\leq m_{s-2}<m_{s-1}=4F_{s-2}=c_s.
\]
This completes the proof.
\end{proof}

For nonincreasing $d$-vectors $\boldsymbol{x}=(x_1,\ldots,x_d)$ and $\boldsymbol{y}=(y_1,\ldots,y_d)$ of
nonnegative real numbers, we say that $\boldsymbol{x}$ is \emph{weakly majorized} by $\boldsymbol{y}$,
and write $\boldsymbol{x}\preceq_w\boldsymbol{y}$, if
\[
\sum_{i=1}^k x_i\leq\sum_{i=1}^k y_i\qquad(1\leq k\leq d).
\]
Their \emph{inner product} is $\boldsymbol{x}\cdot\boldsymbol{y}=\sum_{i=1}^d x_i y_i$.

For a nontrivial $3$-edge cut, Lemma~\ref{res:3.1} expresses $\pmat(G)$ as the inner product of the
root-edge count vectors of the two contractions, with the coordinates indexed by the cut edges. We use
weak majorization to bound this inner product.

\medskip
\begin{lemma}\label{res:3.3}
Let $\boldsymbol{x},\boldsymbol{u},\boldsymbol{y},\boldsymbol{v}$ be nonincreasing nonnegative $d$-vectors. If
$\boldsymbol{x}\preceq_w\boldsymbol{u}$ and $\boldsymbol{y}\preceq_w\boldsymbol{v}$, then, for every permutation
$\pi$ of $\{1,\ldots,d\}$,
\[
\sum_{i=1}^d x_i y_{\pi(i)}\leq\boldsymbol{x}\cdot\boldsymbol{y}\leq\boldsymbol{u}\cdot\boldsymbol{v}.
\]
\end{lemma}
\begin{proof}
The first inequality is the rearrangement inequality. Let $y_{d+1}=0$. By summation by parts,
\[
\boldsymbol{x}\cdot\boldsymbol{y}=\sum_{k=1}^d(y_k-y_{k+1})\sum_{i=1}^k x_i.
\]
Since all coefficients are nonnegative, $\boldsymbol{x}\cdot\boldsymbol{y}\leq\boldsymbol{u}\cdot\boldsymbol{y}$.
Applying the same argument with weights $\boldsymbol{u}$ yields
$\boldsymbol{u}\cdot\boldsymbol{y}\leq\boldsymbol{u}\cdot\boldsymbol{v}$.
\end{proof}

For $s\geq3$, define
\begin{equation}\label{eq:3.8}
W_s=(c_s,\min\{c_s,A_s-c_s\},\max\{0,A_s-2c_s\}).
\end{equation}
By \eqref{eq:3.4} and \eqref{eq:2.6}, $c_s\leq A_s\leq3c_s$, so $W_s$ is nonincreasing and nonnegative with coordinate
sum $A_s$. In particular,
\[
W_3=(2,2,2),\quad W_4=(3,3,3),\quad W_5=(6,6,1),\quad W_6=(10,10,0).
\]
For $s\geq7$, $3F_{s-3}+2<4F_{s-2}$, so $W_s=(4F_{s-2},3F_{s-3}+2,0)$.

\medskip
\begin{lemma}\label{res:3.4}
Let $H$ be a simple $3$-connected cubic bipartite graph on $2s$ vertices with root $r$. Suppose that the three edges
incident with $r$ belong to $\gamma_1,\gamma_2,\gamma_3$ perfect matchings, respectively. Let
$\gamma_{(1)}\geq\gamma_{(2)}\geq\gamma_{(3)}$ be their nonincreasing rearrangement. If $\pmat(H)\leq A_s$, then
\[
(\gamma_{(1)},\gamma_{(2)},\gamma_{(3)})\preceq_w W_s.
\]
\end{lemma}
\begin{proof}
By Lemma~\ref{res:3.2}, $\gamma_i\leq c_s$ for every $i$. Since every perfect matching contains exactly one edge
incident with the root, $\sum_{i=1}^3\gamma_i=\pmat(H)\leq A_s$. Thus, for $k=1,2,3$,
\[
\sum_{i=1}^k\gamma_{(i)}\leq\min\{kc_s,A_s\}=\sum_{i=1}^k(W_s)_i.
\]
This is precisely the required weak majorization.
\end{proof}

The following inequality provides the quantitative estimate needed in the cut decomposition.

\medskip
\begin{lemma}\label{res:3.5}
For all integers $a,b\geq3$,
\begin{equation}\label{eq:3.9}
W_a\cdot W_b<A_{a+b-1}.
\end{equation}
Moreover, if $a+b-1\geq10$ is even, then $W_a\cdot W_b\leq A_{a+b-1}-5$.
\end{lemma}
\begin{proof}
By symmetry, assume $a\leq b$. Let $N=a+b-1$ and $\Phi=A_N-W_a\cdot W_b$.
First suppose $3\leq a\leq b\leq6$. Direct substitution into \eqref{eq:3.8} gives, in lexicographic order of the
ten unordered pairs $(a,b)$, the following values of $\Phi$:
\[
1,\ 2,\ 5,\ 9,\ 4,\ 10,\ 18,\ 5,\ 5,\ 1.
\]
All are positive. If $N\geq10$ is even, then $a+b$ is odd and at least $11$, so the only possible pair is $(5,6)$,
for which $\Phi=125-120=5$.

Next suppose $3\leq a\leq6<b$. The first two coordinates of $W_a$ both equal $c_a$, and the third coordinate of
$W_b$ is zero. Hence $W_a\cdot W_b=c_a A_b$. By the Fibonacci recurrence, for $a=3,4,5,6$, respectively,
\[
\begin{aligned}
A_{b+2}-2A_b&=2F_b-F_{b-1}-2,\\
A_{b+3}-3A_b&=4F_b-2F_{b-1}-4,\\
A_{b+4}-6A_b&=5F_{b-2}-10,\\
A_{b+5}-10A_b&=8F_b-9F_{b-1}-18.
\end{aligned}
\]
Each expression is increasing in $b\geq7$ (by the Fibonacci recurrence), and at $b=7$ their values are
$16,32,15,14$, respectively. Thus, $\Phi\geq14$.

Finally suppose $a,b\geq7$. Set $x=F_{a-3}$, $y=F_{a-4}$, $u=F_{b-3}$ and $v=F_{b-4}$. Then
\[
W_a=(4(x+y),3x+2,0),\qquad W_b=(4(u+v),3u+2,0).
\]
The Fibonacci addition formulas give $L_N=29xu+18yu+18xv+11yv$, whence
\begin{equation}\label{eq:3.10}
\Phi=4xu+2yu+2xv-5yv-6x-6u-2.
\end{equation}
Writing $w=F_{b-5}$, so that $u=v+w$, gives
\begin{equation}\label{eq:3.11}
\Phi=v(6x-3y-6)+w(4x+2y-6)-6x-2.
\end{equation}

Since $a,b\geq7$, we have $v\geq2$, $w\geq1$, $6x-3y-6\geq6$ and $4x+2y-6\geq10$. Therefore
\[
\Phi\geq2(6x-3y-6)+(4x+2y-6)-6x-2=2(5x-2y-10)\geq2.
\]
The last inequality holds because $5x-2y=11$ at $a=7$ and increases with $a$, by the Fibonacci recurrence.
Moreover, if $N$ is even then $a+b$ is odd, so $b\geq8$, $v\geq3$ and $w\geq2$. Thus, the lower bound for $\Phi$
improves by at least $6+10$, giving $\Phi\geq18$. This proves both assertions.
\end{proof}

\medskip
\begin{proposition}\label{res:3.6}
Let $G$ be a simple $3$-connected cubic bipartite graph on $2n$ vertices with a nontrivial $3$-edge cut.
Suppose that $\pmat(H)\leq A_s$ for every simple $3$-connected cubic bipartite graph $H$ on $2s$ vertices
with $3\leq s<n$. Then
\[
\pmat(G)<A_n.
\]
Moreover, if $n\geq10$ is even, then $\pmat(G)\leq A_n-5$.
\end{proposition}
\begin{proof}
By Lemma~\ref{res:3.1}, the contractions $G_X$ and $G_{\overline X}$ are smaller simple $3$-connected cubic
bipartite graphs on $2a$ and $2b$ vertices, with $a,b\geq3$ and $n=a+b-1$. By the induction hypothesis,
$\pmat(G_X)\leq A_a$ and $\pmat(G_{\overline X})\leq A_b$. Let $\boldsymbol{\alpha}$ and $\boldsymbol{\beta}$ be
the nonincreasing root-edge count vectors of the two contractions. By Lemma~\ref{res:3.4},
\[
\boldsymbol{\alpha}\preceq_w W_a,\qquad\boldsymbol{\beta}\preceq_w W_b.
\]
By Lemmas~\ref{res:3.1} and~\ref{res:3.3}, for the permutation $\pi$ corresponding to the cut-edge pairing,
\[
\pmat(G)=\sum_{i=1}^3\alpha_i\beta_{\pi(i)}
\leq W_a\cdot W_b.
\]
Both assertions now follow from Lemma~\ref{res:3.5}.
\end{proof}

\subsection{Essentially 4-edge-connected graphs}
The preceding argument eliminates nontrivial $3$-edge cuts. It remains to consider essentially $4$-edge-connected
graphs, beginning with those without $4$-cycles.

\begin{proposition}\label{res:3.7}
If $G$ is a simple cubic balanced bipartite graph on $2n$ vertices and contains no $4$-cycle, then $\pmat(G)<A_n$.
More precisely, if $n\geq6$, then $\pmat(G)\leq2F_n=A_n-F_{n-3}-2$.
\end{proposition}
\begin{proof}
Since $G$ is cubic and bipartite, its two bipartition classes have the same size and $|E(G)|=3n=n+2n$. By Theorem~\ref{res:2.2},
\begin{equation}\label{eq:3.12}
\pmat(G)\leq2^{2n/3}.
\end{equation}
Let $q=2^{2/3}$. Directly, $q^n<A_n$ for $n=3,4,5$. Since $q<8/5$, \eqref{eq:2.7} gives $F_{j+1}/F_j\geq8/5>q$ for
$j\geq5$. Starting from $q^6=16=2F_6$, induction on $n$ gives $q^n\leq2F_n$ for $n\geq6$.
Finally, by \eqref{eq:2.3} and the Fibonacci recurrence,
\[
A_n-2F_n=2F_{n-1}-F_n+2=F_{n-3}+2>0.
\]
Together with \eqref{eq:3.12}, this proves the assertions.
\end{proof}

For a bipartite graph $G$, let $Q(G)$ be the subgraph consisting of the edges on $4$-cycles of $G$
and their endvertices. Since every $4$-cycle of a bipartite graph is induced, every edge of every
component of $Q(G)$ lies on an induced $4$-cycle in that component.

\medskip
\begin{samepage}
\begin{lemma}\label{res:3.8}
Let $G$ be a simple essentially $4$-edge-connected cubic bipartite graph containing a $4$-cycle. Then exactly one of
the following holds.
\begin{enumerate}
\renewcommand{\labelenumi}{(\roman{enumi})}
\item $G$ is a circular ladder or a M\"obius ladder;
\item some component of $Q(G)$ is an open ladder $\mathcal L_r$, $r\geq2$. Its four corners have four distinct
neighbors outside the ladder, and the graph remaining after deletion of the ladder is connected.
\end{enumerate}
\end{lemma}
\end{samepage}
\begin{proof}
Let $Q$ be a component of $Q(G)$. If $|V(Q)|=4$, then $Q=\mathcal L_2$. If $|V(Q)|=5$, every vertex has degree at
least two, and the bipartition has sizes two and three. The degree sum in the larger class is at least six, while
that in the smaller class is at most six. Equality forces $Q\cong K_{2,3}$. Its three degree-two vertices have
three edges leaving $Q$; no further internal edge is possible. Essential $4$-edge-connectivity forces the opposite
shore to consist of a single vertex, and the completion is $K_{3,3}=ML_3$. Thus, unless (i) holds, $Q$ cannot have
five vertices.

Assume $|V(Q)|\geq6$. Since every edge of $Q$ lies on a $4$-cycle, $\delta(Q)\geq2$. If $\Delta(Q)=2$, then $Q$ is
a cycle and hence a $4$-cycle, a contradiction. Thus, $\Delta(Q)=3$. By Theorem~\ref{res:2.4}, $Q$ is a subgraph of
a circular or M\"obius ladder $H$. By Lemma~\ref{res:2.9}, if $H$ is neither $K_{3,3}$ nor the cube $Q_3\cong
CL_4$, then $Q$, being a connected union of $4$-cycles, is either an open ladder or the whole host $H$. If $Q=H$, then
$Q$ is cubic and connectedness gives $G=H$.
It remains to consider the two exceptional hosts.

\medskip
\begin{claim}
Let $Q$ be a connected subgraph with at least six vertices of $K_{3,3}$ or $Q_3$. If every edge of $Q$ lies on an
induced $4$-cycle of $Q$, then, apart from open or closed ladders, the only possibilities are $K_{3,3}-e$, $Q_3-e$
and $Q_3-v$.
\end{claim}
\begin{proof}
Suppose first that the host is $K_{3,3}$. Then $Q$ has six vertices and minimum degree at least two. It has at
least seven edges, since a connected subgraph with six edges would be a $6$-cycle and would contain no $4$-cycle. With
seven edges, the two omitted edges must be disjoint, because adjacent omitted edges would leave a vertex of degree
one. The remaining graph is $\mathcal L_3$. With eight edges it is $K_{3,3}-e$, and with nine edges it is the whole
host.

Now let the host be $Q_3$. Its six $4$-cycles form three pairs of opposite faces. The union of two adjacent faces is
$\mathcal L_3$; a union of three faces consists either of one face from each opposite pair (giving $Q_3-v$), or of
a pair of opposite faces and a third face (giving $\mathcal L_4$). The union of four faces omits two faces: if the
omitted faces are adjacent, precisely their common edge is missing, giving $Q_3-e$; if they are opposite, every
edge is present. Five or six faces also give the whole cube. Since $Q$ is a connected union of its $4$-cycles and has
at least six vertices, these cases exhaust the possibilities.
\end{proof}

If $Q$ is $K_{3,3}-e$ or $Q_3-e$, its two degree-two vertices are the endvertices of the missing host edge $e$. If $e\in
E(G)$, it completes a $4$-cycle with a three-edge path in $Q$, contradicting the definition of $Q$. Otherwise the
two degree-two vertices supply a $2$-edge cut, a contradiction.

If $Q=Q_3-v$, its three degree-two vertices lie in the same bipartition class. Their remaining incident edges all
leave $V(Q)$, as bipartiteness forbids any edge between these vertices. By essential $4$-edge-connectivity the
opposite shore consists of a single vertex, which completes $Q_3$. Its incident edges lie on $4$-cycles, contradicting
that $Q$ is a component of $Q(G)$.
Thus, unless $G$ is itself a circular or M\"obius ladder, $Q\cong\mathcal L_r$ for some $r\geq2$.

Now we consider the case that $G$ is not a circular ladder or a M\"obius ladder. We first prove that the cut edge
incident to each corner leaves $V(Q)$. Every noncorner vertex of the open ladder already has degree three in $Q$,
so an edge of $E(G[V(Q)])\setminus E(Q)$ could only join two corners. For $r=2$, no such additional corner edge is
possible, because $\mathcal L_2=K_{2,2}$ already contains every edge allowed by the bipartition. For $r\geq3$,
bipartiteness leaves precisely the two possible edges connecting the remaining corners as additional corner edges:
$x_1x_r,y_1y_r$ when $r$ is even, and $x_1y_r,y_1x_r$ when $r$ is odd. If exactly one such edge is present, the
other two corners would supply the only two cut edges from $V(Q)$ to its complement, contradicting
$3$-edge-connectivity. If both were present, they and the two end rungs would form a $4$-cycle; hence both edges
would belong to $Q(G)$, and $Q$ would be the entire ladder graph. Both alternatives are impossible in the present
case. Therefore, all four cut edges leave $V(Q)$.
Label their outside endvertices by denoting the cut edges as
\begin{equation}\label{eq:3.13}
ax_1,\quad by_1,\quad cx_r,\quad dy_r\in E(G).
\end{equation}

\begin{figure}[!t]
\centering
\begin{tikzpicture}[x=1cm,y=1cm,line width=.65pt,every node/.style={font=\small},v/.style={circle,fill=black,inner sep=1.5pt}]
\foreach \i/\x in {1/0,2/1.1,3/2.2,r/4.3}{
\node[v,label=above:$y_{\i}$] (y\i) at (\x,1.25) {};
\node[v,label=below:$x_{\i}$] (x\i) at (\x,0) {};
\draw (y\i)--(x\i);}
\draw (y1)--(y2)--(y3);\draw (x1)--(x2)--(x3);
\draw (y3)--(2.65,1.25);\draw (3.86,1.25)--(yr);\node at (3.25,1.25) {$\cdots$};
\draw (x3)--(2.65,0);\draw (3.86,0)--(xr);\node at (3.25,0) {$\cdots$};
\node[v,label=left:$a$] (a) at (-.95,-.7) {};\node[v,label=left:$b$] (b) at (-.95,1.95) {};
\node[v,label=right:$c$] (c) at (5.25,-.7) {};\node[v,label=right:$d$] (d) at (5.25,1.95) {};
\draw[dashed] (a)--(x1) (b)--(y1) (c)--(xr) (d)--(yr);
\node at (3.25,.625) {$\mathcal L_r$};
\end{tikzpicture}
\caption{An open ladder $\mathcal L_r$ and its four cut edges.}
\label{fig:2}
\end{figure}
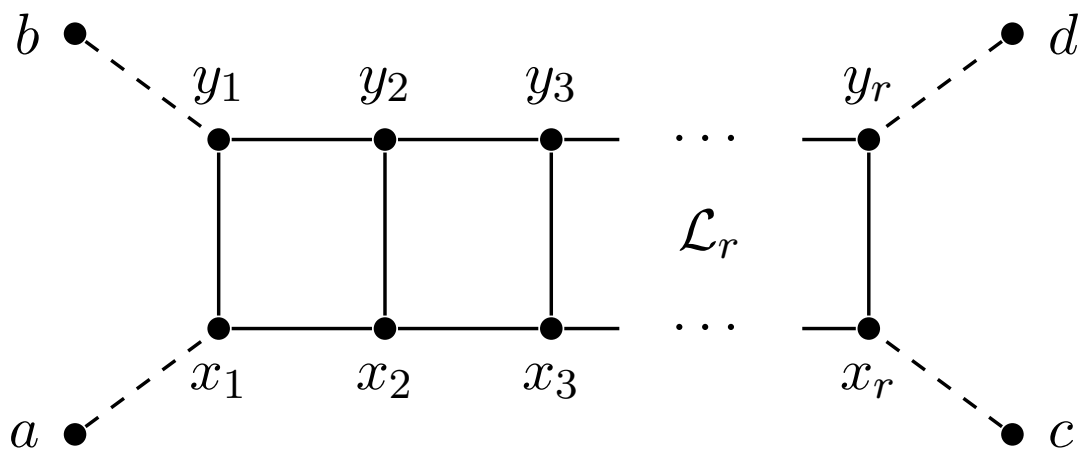

We claim that the vertices $a,b,c,d$ are pairwise distinct. Suppose otherwise that two corners have a common
outside neighbor $w$. By bipartiteness, these corners belong to the same bipartition class and hence lie at
opposite ends of the ladder. The third neighbor of $w$, say $z$, lies outside $\mathcal L_r$: every noncorner
vertex already has degree three in $Q$, and the remaining two corners belong to the same class as $w$.

Now consider the set $S=V(\mathcal L_r)\cup\{w\}$. Its edge cut $C_G(S)$ consists of the two cut edges at the remaining
corners and the edge $wz$. Therefore,
\[
|C_G(S)|=3.
\]
Since $|S|>1$ and $G$ is essentially $4$-edge-connected, its complementary shore consists of a single vertex.
Consequently, $V(G)\setminus S=\{z\}$. By cubicity, the neighbors of $z$ are precisely $w$ and the remaining two
corners. The edge $wz$ forms a new rung. When $r$ is odd, the resulting graph is $CL_{r+1}$, and when $r$ is even,
it is $ML_{r+1}$, up to interchanging the two paths of $\mathcal L_r$ formed by its non-rung edges. Both contradict the assumption that $G$ is neither a circular
ladder nor a M\"obius ladder. Hence $a,b,c,d$ are pairwise distinct.

Finally, set $R=G-V(\mathcal L_r)$. Since the cut in \eqref{eq:3.13} has four edges, Lemma~\ref{res:2.7}(i) implies
that $R$ is connected. If $G$ is a closed ladder, all its edges lie on $4$-cycles, so $Q(G)=G$ and (ii) cannot
hold. Thus, (i) and (ii) are mutually exclusive.
\end{proof}

\subsection{Open and closed ladders}

We continue with the notation of Lemma~\ref{res:3.8}. The dashed edges in Figure~\ref{fig:2} are the four cut edges
joining $\mathcal L_r$ to $a,b,c,d$ outside the ladder. We write
\[
R:=G-V(\mathcal L_r).
\]
For $S\subseteq\{a,b,c,d\}$, write
\[
q_S:=\pmat(R-S).
\]
We define
\begin{equation}\label{eq:3.16}
\begin{aligned}
x&:=q_{\emptyset},\\
y&:=q_{\{a,b\}}+q_{\{c,d\}},\\
z&:=q_{\{a,b,c,d\}},\\
s&:=\begin{cases}
q_{\{a,c\}}+q_{\{b,d\}},&r\text{ even},\\
q_{\{a,d\}}+q_{\{b,c\}},&r\text{ odd}.
\end{cases}
\end{aligned}
\end{equation}
All these quantities are nonnegative integers.

\begin{lemma}\label{res:3.10}
Let $G$ be a simple essentially $4$-edge-connected cubic bipartite graph, and some component of $Q(G)$ is an open
ladder $\mathcal L_r$, $r\geq2$. If the four corners of $\mathcal L_r$ have four distinct neighbors outside the
ladder, then
\begin{equation}\label{eq:3.17}
\pmat(G)=F_{r+1}x+F_ry+F_{r-1}z+s.
\end{equation}
\end{lemma}
\begin{proof}
For each $S\subseteq\{a,b,c,d\}$, let $T_S$ be the set of corners of $\mathcal L_r$ joined to vertices of $S$ by
the four cut edges. Set $\lambda_r(S):=\pmat(\mathcal L_r-T_S)$. Restricting a perfect matching of $G$ that uses precisely these cut edges to the ladder gives a perfect matching of $\mathcal L_r-T_S$. We have
\begin{equation}\label{eq:3.18}
\lambda_r(S)=\begin{cases}
F_{r+1},& S=\emptyset,\\
F_r,& S\in\{\{a,b\},\{c,d\}\},\\
F_{r-1},&S=\{a,b,c,d\},\\
1,&r\text{ even and }S\in\{\{a,c\},\{b,d\}\},\\
1,&r\text{ odd and }S\in\{\{a,d\},\{b,c\}\},\\
0,&\text{otherwise}.
\end{cases}
\end{equation}
Let $\mathcal L_0$ denote the empty graph. If $S=\emptyset$, either the first rung $x_1y_1$ is used, leaving
$\mathcal L_{r-1}$, or the edges $x_1x_2$ and $y_1y_2$ are both used, leaving $\mathcal L_{r-2}$. The initial
values $\pmat(\mathcal L_1)=1$ and $\pmat(\mathcal L_2)=2$ give $F_{r+1}$. Removing both vertices of one end column
gives $F_r$, and removing both end columns gives $F_{r-1}$. If one corner at each end is deleted, the remaining
vertex in the first column must be matched to its neighbor in the second column. This forces the choice of an edge between each successive pair of columns, alternating between the two paths formed by the non-rung edges. This yields a unique
perfect matching precisely for the pairs listed in \eqref{eq:3.18}. The other pairs have no perfect matching, and
odd $|S|$ leaves an odd number of vertices.

By Lemma~\ref{res:2.6} applied to the cut $C_G(V(\mathcal L_r))$, we have
\[
\pmat(G)=\sum_{S\subseteq\{a,b,c,d\}}\lambda_r(S)q_S,
\]
and substitution from \eqref{eq:3.18} gives \eqref{eq:3.17}.
\end{proof}

We now construct comparison graphs for the inductive bounds. The vertices $a,b$ lie in opposite bipartition
classes of $G$, as do $c,d$. If $ab$ were an edge of $G$, the $4$-cycle $ax_1y_1ba$ would place $a,b$ in the
component $\mathcal L_r$ of $Q(G)$, a contradiction. The same argument at the other end excludes $cd$.
Thus, $ab,cd\notin E(G)$. Let
\begin{equation}
 H_0:=R+ab+cd,\label{eq:3.19}
\end{equation}
which is a simple connected cubic bipartite graph. If $|V(R)|=2t$, then $H_0$ has $2t$ vertices and
\begin{equation}
\pmat(H_0)=x+y+z.\label{eq:3.20}
\end{equation}
Because a simple cubic bipartite graph on $2n$ vertices has at least six vertices, it follows that $t\geq3$.
Also
\begin{equation}
n=r+t.\label{eq:3.21}
\end{equation}

Next, we construct the second comparison graph $K$ by replacing $\mathcal L_r$ with a single $4$-cycle. Join the
four vertices of the new cycle to $a,b,c,d$ in cyclic order $a,b,d,c$ when $r$ is even and $a,b,c,d$ when $r$ is
odd. These orders preserve bipartiteness. Let $K$ be the resulting graph and let $J$ be its replacement $4$-cycle.
We apply Lemma~\ref{res:2.6} to the edge cut $C_K(V(J))$. A perfect matching of $K$ meets this cut in zero, two,
or four edges. If it uses none, the two perfect matchings of $J$ contribute $2x$. If it uses all four, the
contribution is $z$. If it uses two, their endvertices in $J$ must be adjacent, so the remaining two vertices of
$J$ can be matched by their common edge. By the stated cyclic orders, the corresponding terms sum to $y+s$.
Consequently,
\begin{equation}
\pmat(K)=2x+y+z+s.\label{eq:3.22}
\end{equation}
The graph $K$ has $2(t+2)$ vertices.

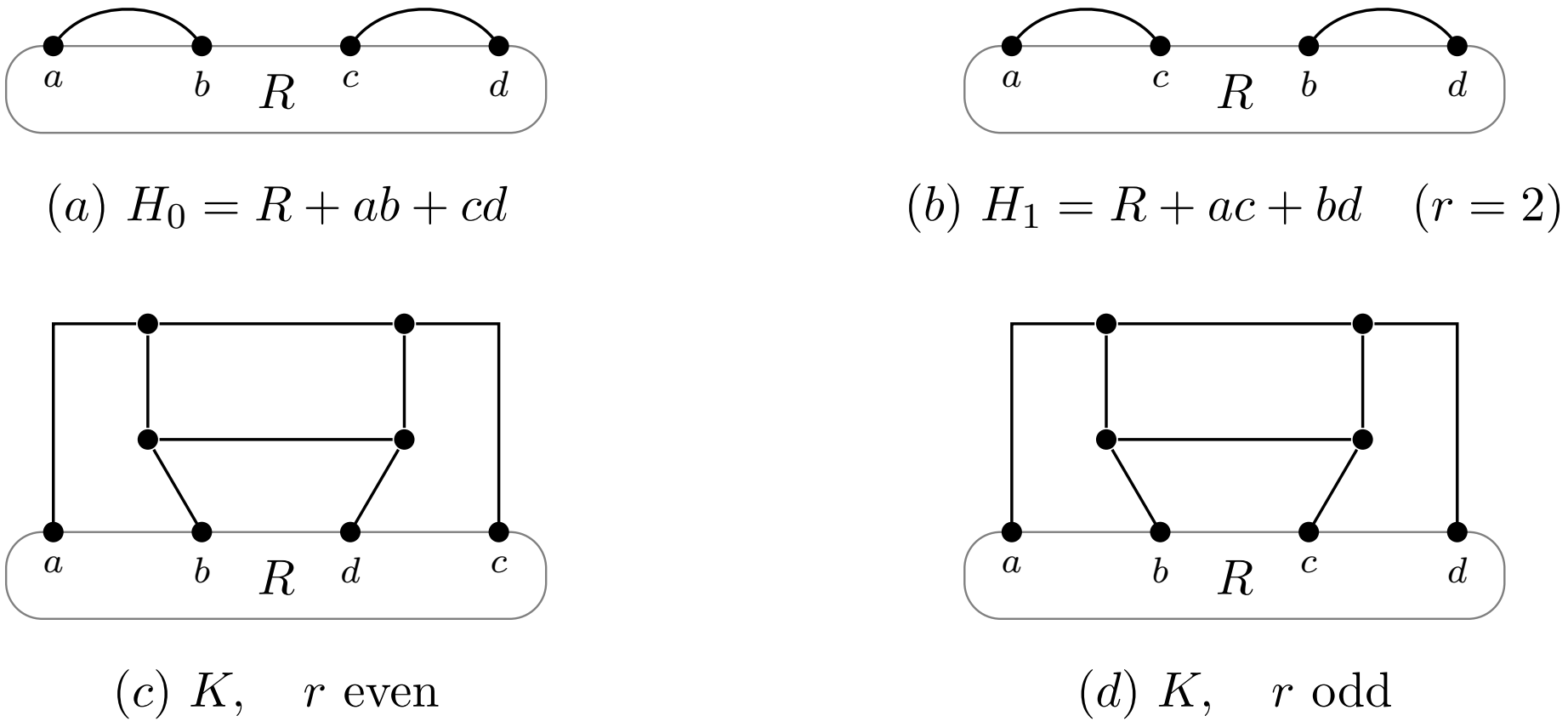
\begin{figure}[!t]
\centering
\begin{tikzpicture}[x=1.05cm,y=0.90cm,line width=0.65pt,every node/.style={font=\small},v/.style={circle,fill=black,inner sep=1.6pt},res/.style={draw=gray,line width=0.45pt,rounded corners=8pt}]
\newcommand{\residual}[4]{%
 \draw[res] (-0.35,-0.75) rectangle (3.65,0);
 \node at (1.65,-0.39) {$R$};
 \foreach \x/\lab in {0/#1,1.1/#2,2.2/#3,3.3/#4}{%
  \node[v] at (\x,0) {};
  \node[font=\scriptsize,below] at (\x,-0.05) {$\lab$};
 }}
\begin{scope}[shift={(0,4.2)}]
 \residual{a}{b}{c}{d}
 \draw (0,0) to[bend left=58] (1.1,0);
 \draw (2.2,0) to[bend left=58] (3.3,0);
 \node at (1.65,-1.4) {$(a)\ H_0=R+ab+cd$};
\end{scope}
\begin{scope}[shift={(7.1,4.2)}]
 \residual{a}{c}{b}{d}
 \draw (0,0) to[bend left=58] (1.1,0);
 \draw (2.2,0) to[bend left=58] (3.3,0);
 \node at (1.65,-1.4) {$(b)\ H_1=R+ac+bd\quad(r=2)$};
\end{scope}
\begin{scope}[shift={(0,0)}]
 \residual{a}{b}{d}{c}
 \node[v] (A) at (0.7,1.8) {};
 \node[v] (B) at (0.7,0.8) {};
 \node[v] (D) at (2.6,0.8) {};
 \node[v] (C) at (2.6,1.8) {};
 \draw (A)--(B)--(D)--(C)--(A);
 \draw (0,0)--(0,1.8)--(A);
 \draw (1.1,0)--(B);
 \draw (2.2,0)--(D);
 \draw (3.3,0)--(3.3,1.8)--(C);
 \node at (1.65,-1.4) {$(c)\ K,\quad r\text{ even}$};
\end{scope}
\begin{scope}[shift={(7.1,0)}]
 \residual{a}{b}{c}{d}
 \node[v] (A) at (0.7,1.8) {};
 \node[v] (B) at (0.7,0.8) {};
 \node[v] (C) at (2.6,0.8) {};
 \node[v] (D) at (2.6,1.8) {};
 \draw (A)--(B)--(C)--(D)--(A);
 \draw (0,0)--(0,1.8)--(A);
 \draw (1.1,0)--(B);
 \draw (2.2,0)--(C);
 \draw (3.3,0)--(3.3,1.8)--(D);
 \node at (1.65,-1.4) {$(d)\ K,\quad r\text{ odd}$};
\end{scope}
\end{tikzpicture}
\caption{The comparison graphs $H_0$, $H_1$ and $K$.}
\label{fig:3}
\end{figure}

For $r=2$, the same argument excludes $ac$ and $bd$, which would complete the $4$-cycles $ax_1x_2ca$ and
$by_1y_2db$, respectively. Let $H_1:=R+ac+bd$. Figure~\ref{fig:3} illustrates $H_0$, $K$ and $H_1$.

To apply the inductive bounds to $K$, it remains to verify that it is $3$-connected. This is established in the following lemma.

\medskip
\begin{lemma}\label{res:3.11}
The graph $K$ is a simple cubic $3$-connected bipartite graph.
\end{lemma}
\begin{proof}
Simplicity, cubicity, and bipartiteness follow from the construction and the distinctness of $a,b,c,d$. By
Lemma~\ref{res:2.8}, it suffices to prove $3$-edge-connectivity of $K$.
Let $C_4$ denote the replacement $4$-cycle in $K$, and let $J$ be either $\mathcal L_r$ in $G$ or $C_4$ in $K$. For $T\subseteq\{a,b,c,d\}$, put the vertices of $T$ on one shore and the other vertices of $\{a,b,c,d\}$ on the opposite shore. Let $\mu_J(T)$ be the minimum, over all assignments of the vertices of $J$ to the two shores, of the number of edges between the shores among the edges of $J$ and the four edges joining $J$ to $R$. We claim that
\begin{equation}
\mu_{\mathcal L_r}(T)=\mu_{C_4}(T)=\min\{|T|,4-|T|\}.\label{eq:3.23}
\end{equation}
The upper bound follows by placing every vertex of $J$ on a shore containing at least two of $a,b,c,d$. For the
lower bound, if all vertices of $J$ lie on one shore, at least $\min\{|T|,4-|T|\}$ edges joining $J$ to $R$ cross.
Otherwise at least two edges of $J$ cross, since both $\mathcal L_r$ and the $4$-cycle are connected and
bridgeless.

Now suppose that $K$ has an edge cut of size at most two. First, if all vertices of $R$ lie on the same shore, the
other shore is a nonempty subset of the replacement cycle. If it consists of the whole cycle, four edges joining the cycle to $R$ cross. Otherwise at least two cycle edges and at least one edge joining the cycle to $R$ cross, a contradiction.
Thus, both shores contain vertices of $R$. Let $T$ consist of the vertices of $\{a,b,c,d\}$ on one shore. Keep the partition of $R$
and place the vertices of $\mathcal L_r$ to attain $\mu_{\mathcal L_r}(T)$. By \eqref{eq:3.23}, the number of
crossing edges outside $E(R)$ does not increase, and the edges of $R$ crossing the cut remain unchanged. Both
shores are nonempty. This gives an edge cut of $G$ of size at most two, contradicting its $3$-edge-connectivity.
\end{proof}

\begin{proposition}\label{res:3.12}
Let $G$ be in the open-ladder setting of Lemma~\ref{res:3.8}(ii), with $2n=2(r+t)$ vertices and $r\geq2$. Assume
that every simple $3$-connected cubic bipartite graph $H$ on $2k$ vertices with $3\leq k<n$ satisfies
$\pmat(H)\leq A_k$. Then
\[
\pmat(G)<A_n.
\]
Moreover, if $n\geq10$, then
\[
\pmat(G)\leq A_n-5.
\]
\end{proposition}
\begin{proof}
Let $m_t$ be the bound in Theorem~\ref{res:1.1} for simple connected cubic graphs on $2t$ vertices.

\textit{Case 1: $r\geq3$.}
The graph $H_0$ satisfies the hypotheses of Theorem~\ref{res:1.1}. The graph $K$ is $3$-connected by
Lemma~\ref{res:3.11} and has $2(t+2)<2n$ vertices, so the induction hypothesis applies to $K$.
By \eqref{eq:3.20} and \eqref{eq:3.22},
\begin{align}
x+y+z&=\pmat(H_0)\leq m_t, \label{eq:3.24}\\
2x+y+z+s&=\pmat(K)\leq A_{t+2}. \label{eq:3.25}
\end{align}
Since $F_{r-1}\leq F_r$ and $F_r-1\leq F_{r+1}-2$, \eqref{eq:3.17} gives
\[
\begin{aligned}
\pmat(G)
&\leq (2x+y+z+s)+(F_{r+1}-2)x+(F_r-1)(y+z)\\
&\leq A_{t+2}+(F_{r+1}-2)(x+y+z)\\
&\leq A_{t+2}+(F_{r+1}-2)m_t.
\end{aligned}
\]

For $t=3$, we use the exact counts in $H_0\cong K_{3,3}$. Each of $ab$ and $cd$ belongs to two
perfect matchings, and exactly one perfect matching contains both. Of the six perfect matchings,
three contain neither edge, two contain exactly one, and one contains both. Thus, $(x,y,z)=(3,2,1)$.
By \eqref{eq:3.25}, $s\leq A_5-9=4$. Substituting in \eqref{eq:3.17} gives
\[
A_{r+3}-\pmat(G)
\geq A_{r+3}-\bigl(3F_{r+1}+2F_r+F_{r-1}+4\bigr)
=2(F_r-1).
\]
This is positive for $r\geq3$ and is at least $24$ if $n=r+3\geq10$.

For $t\geq4$, let $\Delta_{r,t}=A_{r+t}-\bigl(A_{t+2}+(F_{r+1}-2)m_t\bigr)$.
Then $A_n-\pmat(G)\geq\Delta_{r,t}$. Substituting the values of $m_t$ from Theorem~\ref{res:1.1}
and using the Fibonacci recurrence gives
\begin{align}
\Delta_{r,4}&=2F_{r-2}, \label{eq:3.26}\\
\Delta_{r,5}&=3F_{r-1}+5F_{r-2}-3, \label{eq:3.27}\\
\Delta_{r,t}&=3(F_r-1)F_{t-2}-(F_{r-1}-1)F_{t-3}
                  \qquad (t\geq6). \label{eq:3.28}
\end{align}
The first two expressions are positive for $r\geq3$. If $r+t\geq10$, their lower bounds are $6$
for $t=4$ (when $r\geq6$) and $16$ for $t=5$ (when $r\geq5$). For $t\geq6$, since
$F_{t-3}\leq F_{t-2}$ and $3(F_r-1)-(F_{r-1}-1)\geq3$, we have
$\Delta_{r,t}\geq3F_{t-2}\geq9$.

\textit{Case 2: $r=2$.}
By construction, $H_1$ is a simple connected cubic bipartite graph on $2t$ vertices. Counting its perfect
matchings according to which added edges they use
gives $\pmat(H_1)=x+z+s$. By \eqref{eq:3.17} and \eqref{eq:3.20},
\[
\pmat(G)=\pmat(H_0)+\pmat(H_1)-z\leq 2m_t.
\]
For $t=3,4,5$, the difference $A_{t+2}-2m_t$ is $1,2,5$, respectively. For $t\geq6$,
\begin{equation}\label{eq:3.29}
A_{t+2}-2m_t=3F_{t-2}-F_{t-3}+2=2F_{t-2}+F_{t-4}+2>0.
\end{equation}
If $n=t+2\geq10$, then $t\geq8$, and this difference is at least $21$.

Both cases give $\pmat(G)<A_n$, with $A_n-\pmat(G)\geq5$ whenever $n\geq10$.
\end{proof}

\begin{lemma}\label{res:3.13}
For every $n\geq3$, the graphs $CL_n$ and $ML_n$ are simple cubic and $3$-connected.
\end{lemma}
\begin{proof}
Simplicity and cubicity are immediate from the definitions. By Lemma~\ref{res:2.8}, it is enough to prove $3$-edge-connectivity.
First let $G=CL_n$. For a nonempty proper subset $S$ of $V(G)$, the edge cut $C_G(S)$ consists of the edges
with exactly one endvertex in $S$. Its shores are $S$ and $V(G)\setminus S$. Each of the two cycles formed by the
non-rung edges meets $C_G(S)$ in an even number of edges. If neither cycle meets the cut, the two cycles must
lie on opposite shores, so all $n\geq3$ rungs belong to the cut. If $|C_G(S)|\leq2$ and one cycle meets the cut,
it contributes two edges and the other cycle lies entirely on one shore. No rung belongs to the cut, so both
endvertices of each rung lie on the same shore. This would place the first cycle entirely on that shore as well, a
contradiction. Thus, $CL_n$ is $3$-edge-connected.

Now let $G=ML_n$. Its \emph{antipodal map} sends $z_i$ to $z_{i+n}$ with indices taken modulo $2n$.
Suppose that the edge cut $C_G(S)$ has at most two edges, where $S$ is a nonempty proper subset of $V(G)$.
The Hamiltonian cycle of non-rung edges meets the cut in a positive even number of
edges, hence in exactly two. Thus, $S$ consists of consecutive vertices on this cycle. Since no rung belongs
to the cut, the antipodal map sends $S$ to itself and permutes the two cycle edges in the cut. These edges must
therefore be antipodal. But deleting two antipodal edges leaves two paths that the antipodal map interchanges,
so it interchanges the shores. This contradiction proves that $ML_n$ is $3$-edge-connected.
\end{proof}

A path on $k$ vertices has $F_{k+1}$ matchings, including the empty matching. The initial counts for $k=0,1$
are both $1$, and distinguishing whether the edge at one end is used gives the Fibonacci recurrence for
$k\geq2$. For $n\geq3$, a matching of the cycle $C_n$ on vertices $1,\ldots,n$ that omits the edge $\{n,1\}$ is a matching of the path on $n$ vertices formed
by deleting that edge. A matching that uses it is determined by a matching of the path on the remaining
$n-2$ vertices. Thus, the number of matchings of $C_n$ is
\begin{equation}\label{eq:3.30}
F_{n+1}+F_{n-1}=L_n.
\end{equation}

\begin{lemma}\label{res:3.14}
For $n\geq3$,
\begin{align}
\pmat(CL_n)&=\begin{cases}
L_n+2,&n\text{ even},\\
L_n,&n\text{ odd},
\end{cases}\label{eq:3.31}\\
\pmat(ML_n)&=\begin{cases}
L_n,&n\text{ even},\\
L_n+2,&n\text{ odd}.
\end{cases}\label{eq:3.32}
\end{align}
\end{lemma}
\begin{proof}
For either closed ladder, label its rungs $1,\ldots,n$, with label $i$ assigned to $x_iy_i$ in $CL_n$ and to
$z_iz_{i+n}$ in $ML_n$. Let $C_n$ be the \emph{auxiliary cycle} obtained by contracting each rung to a vertex and
replacing each pair of parallel edges by a single edge. The edge $\{i,i+1\}$ of $C_n$ represents the two
non-rung edges of the ladder joining the endvertices of rungs $i$ and $i+1$, with indices taken modulo $n$. A perfect matching of the ladder that uses at least one rung corresponds to a matching of $C_n$
that leaves at least one vertex uncovered. A rung used by the perfect matching leaves its index uncovered in $C_n$. In each maximal block of unused
rungs, the two endvertices of the first rung must be matched to those of the next rung. Repeating this
step pairs the rungs in the block. Each pair gives one edge of the matching of $C_n$.
Conversely, each matched pair of indices specifies those two
non-rung edges, and each uncovered index specifies its rung.

To count perfect matchings of the ladder that use a rung, count the matchings of $C_n$ that leave at least
one vertex uncovered. By \eqref{eq:3.30}, $C_n$ has $L_n$ matchings in all. If $n$ is even, exactly two
cover every vertex, obtained by choosing alternate edges around the cycle. If $n$ is odd, no matching
covers every vertex. Thus, the number of perfect matchings of the ladder that use at least one rung is
$L_n-2$ for even $n$ and $L_n$ for odd $n$. We now count those that use no rung.

In $CL_n$, deleting all rungs leaves two disjoint $n$-cycles. If $n$ is odd there is no rung-free perfect matching,
so the total is $L_n$. If $n$ is even, each cycle has two perfect matchings, giving four perfect matchings that use no rung.
Together with the $L_n-2$ matchings containing a rung, this gives $L_n+2$ and proves \eqref{eq:3.31}.

Deleting the rungs of $ML_n$ leaves a single cycle of length $2n$. Fix a vertex of this cycle. Either
incident edge can be chosen to match it, since deleting the endvertices of that edge leaves a path
on $2n-2$ vertices with a unique perfect matching. Thus, $ML_n$ has exactly two perfect matchings
that use no rung. Adding these to the count for matchings that use a rung gives $(L_n-2)+2=L_n$ for
even $n$ and $L_n+2$ for odd $n$, proving \eqref{eq:3.32}.
\end{proof}

The preceding estimates and the exact counts for closed ladders give the following theorem.
\begin{theorem}\label{res:3.15}
Let $G$ be a simple $3$-connected cubic bipartite graph on $2n$ vertices, where $n\geq3$. Then
\[
\pmat(G)\leq A_n=L_n+2.
\]
Equality holds if and only if $G\cong CL_n$ when $n$ is even, or $G\cong ML_n$ when $n$ is odd.
Moreover, if $n\geq10$ is even and $G\not\cong CL_n$, then $\pmat(G)\leq A_n-5$.
\end{theorem}
\begin{proof}
We use strong induction on $n$. For $n=3$, the only simple cubic bipartite graph on six vertices is
$K_{3,3}=ML_3$, and $\pmat(K_{3,3})=6=A_3$. Assume $n>3$ and that the theorem holds for all smaller
parameters. If $G$ has a nontrivial $3$-edge cut, Proposition~\ref{res:3.6} gives $\pmat(G)<A_n$
and, for even $n\geq10$, gives $\pmat(G)\leq A_n-5$. We may therefore assume that $G$ is essentially
$4$-edge-connected. If $G$ has no $4$-cycle, Proposition~\ref{res:3.7} gives $\pmat(G)<A_n$ and,
for $n\geq10$, gives $\pmat(G)\leq A_n-F_{n-3}-2\leq A_n-15$. If $G$ contains a $4$-cycle and
has an open ladder as a component of $Q(G)$ as in Lemma~\ref{res:3.8}(ii), then
Proposition~\ref{res:3.12} gives $\pmat(G)<A_n$ and, for $n\geq10$, gives $\pmat(G)\leq A_n-5$.

By Lemma~\ref{res:3.8}, the remaining case is that $G$ is a circular or M\"obius ladder.
Bipartiteness forces $G\cong CL_n$ for even $n$ or $G\cong ML_n$ for odd $n$, and
Lemma~\ref{res:3.14} gives $\pmat(G)=A_n$ in both cases. Conversely, the ladders with these parities
are bipartite, and Lemma~\ref{res:3.13} shows that they are simple, cubic, and $3$-connected.
Thus, they attain equality. For even $n\geq10$, the only bipartite closed ladder on $2n$ vertices
is $CL_n$. Hence the estimates above give $\pmat(G)\leq A_n-5$ whenever $G\not\cong CL_n$.
\end{proof}

\section{The General Case}

We use bipartite double covers and the bounds from Section~\ref{sec:bipartite} to show that a simple
$3$-connected nonbipartite cubic graph on $2n$ vertices has at most $L_n$ perfect matchings.
We then recover the extremal graphs from their covers.

\subsection{Bipartite double covers}
Let $G$ be a simple graph. The \emph{bipartite double cover} $D(G)$ of $G$ has vertex set
$V(G)\times\{0,1\}$. Its edges are $(u,0)(v,1)$ and $(u,1)(v,0)$ for each $uv\in E(G)$.
The \emph{projection} $\pi:V(D(G))\to V(G)$ is given by $\pi((v,i))=v$. The two \emph{lifts} of a vertex $v$ are $(v,0)$ and $(v,1)$.
The two edges of $D(G)$ corresponding to $uv$ are its lifts. The graph $D(G)$ is simple and bipartite.

Suppose that $G$ is connected and nonbipartite, and choose a vertex $w$ on an odd cycle of $G$.
Traversing this cycle once from $(w,0)$ in the cover leads to $(w,1)$, since each edge switches the
second coordinate. For any vertex $v$ of $G$, a $w,v$-path in $G$ lifts to two paths that start at
the two lifts of $w$ and end at the two lifts of $v$. Thus, $D(G)$ is connected. If $G$ is connected
and bipartite with bipartition $(A,B)$, every edge of $D(G)$ lies within one of the two vertex sets
\[
(A\times\{0\})\cup(B\times\{1\})\quad\text{and}\quad
(A\times\{1\})\cup(B\times\{0\}).
\]
Each set induces a copy of $G$, so these are the vertex sets of the two components of $D(G)$.

The following inequality is used by Alon and Friedland~\cite{AlonFriedland} in their proof of the
degree-sequence bound for perfect matchings. Horak and Kim~\cite{HorakKim} state it for
simple cubic graphs. We give a direct proof for simple graphs.

\medskip
\begin{lemma}\label{res:4.1}
Let $G$ be a simple graph. Then
\begin{equation}\label{eq:4.1}
\bigl(\pmat(G)\bigr)^2\leq\pmat(D(G)).
\end{equation}
\end{lemma}
\begin{proof}
We construct an injection from $\mathcal M(G)\times\mathcal M(G)$ into $\mathcal M(D(G))$.
Assign distinct integer labels to the vertices of $G$, and let $(M_1,M_2)$ be an ordered pair
of perfect matchings of $G$.
Form a spanning multigraph $H$ on $V(G)$ by taking one copy of each edge of $M_1$ and one copy of
each edge of $M_2$. At each vertex, one edge-copy comes from each matching, so the components of
$H$ are even cycles that alternate between the two matchings. A common edge gives a $2$-cycle
of parallel copies in $H$. Orient the two copies in opposite directions. For each cycle $C$ of
$H$ of length at least four, let $w$ be the vertex of $C$ with the smallest label. Orient $C$
cyclically so that its $M_1$-edge incident with $w$ is directed from $w$ to the next vertex of $C$.
Let $N$ consist of the edges $(u,0)(v,1)$ of $D(G)$ for which $H$ has an edge directed from $u$ to $v$.
For each vertex $u$ of $G$, the unique edge of $H$ directed out of $u$ gives the edge of $N$ incident with
$(u,0)$, and the unique edge of $H$ directed into $u$ gives the edge of $N$ incident with $(u,1)$.
Thus, $N$ is a perfect matching of $D(G)$.

Let $N$ be a perfect matching of $D(G)$ obtained by this construction. Replacing each edge $(u,0)(v,1)$ of $N$
by a copy of the edge $uv$ of $G$ directed from $u$ to $v$ recovers the oriented multigraph $H$.
For each directed $2$-cycle, its underlying edge of $G$ belongs to both $M_1$ and $M_2$. On each longer
directed cycle, the edge of $G$ underlying the outgoing edge at the vertex with the smallest label belongs
to $M_1$. Follow the cycle to assign its remaining
edges alternately to $M_2$ and $M_1$. Thus, $N$ determines $(M_1,M_2)$ uniquely.
\end{proof}

\medskip
\begin{lemma}\label{res:4.2}
If $G$ is a simple $3$-connected nonbipartite cubic graph, then $D(G)$ is a simple $3$-connected cubic bipartite graph.
\end{lemma}
\begin{proof}
The construction makes $D(G)$ simple, cubic, and bipartite. Since $G$ is connected and nonbipartite,
$D(G)$ is connected. Let $S$ be a set of one or two vertices of $D(G)$, and let $\pi$ be the projection
defined above. First suppose that $\pi(S)=\{v\}$,
so $S$ consists of one or both lifts of $v$. The graph $G-v$ is connected by the $3$-connectivity
of $G$. If $G-v$ is bipartite, Lemma~\ref{res:2.5}(i) implies that all three neighbors of $v$ lie
in the same bipartition class. Placing $v$ in the other class then gives a bipartition of $G$,
a contradiction. Thus, $G-v$ is connected and nonbipartite, so its bipartite double cover $D(G-v)$
is connected by the observation preceding Lemma~\ref{res:4.1}. If both lifts of $v$ are
deleted, then $D(G)-S=D(G-v)$. If only one lift of $v$ is deleted, the remaining lift is adjacent
to one lift of each neighbor of $v$ in $G$, and these neighbors of the remaining lift lie in
$D(G-v)$. Thus, $D(G)-S$ is connected in either case.

Now suppose that $\pi(S)=\{u,v\}$ with $u\ne v$, and let $H=G-\{u,v\}$. Then $H$ is connected, and
$D(G)-S$ consists of $D(H)$ and one lift of each of $u$ and $v$. Each surviving lift has a neighbor in
$D(H)$ because $u$ and $v$ each have at least two neighbors in $H$. If $H$ is nonbipartite, its cover
is connected, and so is $D(G)-S$. Suppose that $H$ is bipartite with bipartition $(A,B)$. A surviving
lift whose projection has neighbors in both $A$ and $B$ joins the two components of $D(H)$.
We show that such a lift exists. Otherwise, the neighbors in $H$ of each of $u$ and $v$ lie in a
single class. Place $u$ and $v$ in the classes opposite their respective neighbors in $H$.
All edges from $\{u,v\}$ to $H$ then join opposite classes. If $uv\notin E(G)$, the resulting
partition is already a bipartition of $G$. If $uv\in E(G)$, four edges join
$\{u,v\}$ to $H$, with two incident with each class by Lemma~\ref{res:2.5}(ii). Since $u$ and $v$
each send two edges to $H$ and their respective neighbors lie in a single class, they have neighbors
in different classes. Thus, $uv$ also joins opposite classes. In either case, we obtain a bipartition of $G$,
a contradiction. Hence one of the surviving lifts joins the two components of $D(H)$, and the
other has a neighbor in $D(H)$. Therefore $D(G)-S$ is connected in every case, and $D(G)$ is
$3$-connected.
\end{proof}

\subsection{Proofs of the main theorems}
\begin{proof}[Proof of Theorem~\ref{res:1.2}]
For bipartite $G$, Theorem~\ref{res:3.15} gives both the upper bound and the equality cases. Suppose that $G$
is nonbipartite. By Lemma~\ref{res:4.2}, $D(G)$ is a simple $3$-connected cubic bipartite graph on $4n$ vertices.
By Lemma~\ref{res:4.1}, $\pmat(D(G))$ is at least the square of $\pmat(G)$. Applying
Theorem~\ref{res:3.15} to the $4n$-vertex graph $D(G)$ gives $\pmat(D(G))\leq A_{2n}$. Thus,
\begin{equation}\label{eq:4.2}
\bigl(\pmat(G)\bigr)^2\leq\pmat(D(G))\leq A_{2n}.
\end{equation}

By \eqref{eq:2.5} and the definition of $A_k$,
\[
A_{2n}=L_{2n}+2=L_n^2-2(-1)^n+2
=\begin{cases}
L_n^2,& n\text{ even},\\
L_n^2+4,& n\text{ odd}.
\end{cases}
\]
Since $n\geq3$, we have $L_n\geq4$. It follows from \eqref{eq:4.2} that
\[
\bigl(\pmat(G)\bigr)^2\leq A_{2n}\leq L_n^2+4<(L_n+1)^2.
\]
Since $\pmat(G)$ is a nonnegative integer, $\pmat(G)\leq L_n=A_n-2$. Thus, equality in the bound $A_n$ occurs
precisely in the bipartite cases specified by Theorem~\ref{res:3.15}.
\end{proof}

\medskip
\begin{proof}[Proof of Theorem~\ref{res:1.3}]
Let $G$ be a simple $3$-connected nonbipartite cubic graph on $2n$ vertices. By \eqref{eq:4.2}
and the identity $A_{2n}=L_n^2+2-2(-1)^n$,
\[
\bigl(\pmat(G)\bigr)^2\leq\pmat(D(G))\leq A_{2n}\leq L_n^2+4<(L_n+1)^2,
\]
where the last inequality holds since $L_n\geq4$ for $n\geq3$. Thus, $\pmat(G)\leq L_n$.
For odd $n$, $CL_n$ is nonbipartite, and for even $n$, $ML_n$ is nonbipartite.
By Lemmas~\ref{res:3.13} and~\ref{res:3.14}, these graphs meet the hypotheses and attain the bound.

Suppose that $\pmat(G)=L_n$. For $n=3$, the complement of $G$ is a $2$-regular graph on six
vertices. It is either a $6$-cycle or two disjoint triangles, whose complements are $CL_3$ and
$K_{3,3}$, respectively. Since $G$ is nonbipartite, $G\cong CL_3$. We may therefore assume that
$n\geq4$. We first show that $D(G)\cong CL_{2n}$. If $n$ is even, then $A_{2n}=L_n^2$,
so \eqref{eq:4.2} gives $\pmat(D(G))=A_{2n}$. As $D(G)$ has $4n$ vertices and $2n$ is even,
the equality statement of Theorem~\ref{res:3.15} gives $D(G)\cong CL_{2n}$.
Now suppose that $n$ is odd. Since $n\geq4$, we have $n\geq5$. The graph $D(G)$ has $4n$
vertices, so half its order is the even integer $2n\geq10$. If $D(G)\not\cong CL_{2n}$,
the stronger bound in Theorem~\ref{res:3.15} gives $\pmat(D(G))\leq A_{2n}-5$.
By \eqref{eq:2.5}, $A_{2n}=L_{2n}+2=L_n^2+4$ for odd $n$. Hence $\pmat(D(G))\leq L_n^2-1$,
contrary to $\pmat(D(G))\geq\bigl(\pmat(G)\bigr)^2=L_n^2$. Therefore $D(G)\cong CL_{2n}$.

To determine $G$ from $D(G)\cong CL_{2n}$, we identify which pairs of ladder vertices are
lifts of the same vertex of $G$. The bipartition classes of $D(G)$ are $V(G)\times\{0\}$ and $V(G)\times\{1\}$. Let $\tau$ be the
automorphism of $D(G)$ defined by $\tau(v,a)=(v,1-a)$. For each $v\in V(G)$, it interchanges
$(v,0)$ and $(v,1)$.
Thus, the orbit of either lift of $v$ is $\{(v,0),(v,1)\}$, with one vertex in each class. The two lifts of $v$
are nonadjacent, since $G$ has no loops. The three neighbors of $(v,a)$ are the lifts
$(u,1-a)$ of the three distinct neighbors $u$ of $v$ in $G$, so they lie in distinct
$\tau$-orbits. To describe the action of $\tau$ on $CL_{2n}$, index its rungs in cyclic order. Label the endvertices of
rung $i$ as $(i,0)$ and $(i,1)$ so that the second coordinate is constant on each of the
two cycles left after deleting the rungs. Here $i$ is taken modulo $2n$ and the second coordinate modulo two.

By Lemma~\ref{res:2.9}(ii), the rungs of $CL_{2n}$ are exactly the edges that belong to two
$4$-cycles. Since $\tau$ preserves the number of $4$-cycles containing any edge, it permutes
the rungs. Let $C$ be the graph on the rung indices in which two indices are adjacent
if and only if a non-rung edge of $CL_{2n}$ joins their rungs. Such an edge joins two rungs
exactly when their indices are consecutive modulo $2n$, so $C$ is a cycle of length $2n$.
Let $\sigma(i)$ be the index of the rung to which $\tau$ sends rung $i$. Since $\tau$ preserves
non-rung edges, $\sigma$ preserves adjacency in $C$ and is therefore an automorphism of $C$.
The map $\tau$ sends the endvertices of rung $i$ to those of rung $\sigma(i)$, so $\tau(i,j)=(\sigma(i),j+\varepsilon_i)$, where
$\varepsilon_i=0$ if the second coordinates are preserved and $\varepsilon_i=1$ if they are
exchanged. The edge $(i,0)(i+1,0)$ is a non-rung edge, so its image joins two vertices with
the same second coordinate. These coordinates are $\varepsilon_i$ and $\varepsilon_{i+1}$.
Thus, $\varepsilon_i=\varepsilon_{i+1}$ for every $i$, and the $\varepsilon_i$ have a common
value $\varepsilon$.

The automorphism $\sigma$ of the cycle $C$ on the rung indices is either a rotation or a reflection.
Let $k=\sigma(0)$, where $0\leq k<2n$. If $\sigma$ is a reflection, then $\sigma(i)=k-i$ modulo $2n$.
If $k$ is even, then $\sigma(k/2)=k/2$, so $\sigma$ fixes the rung with index $k/2$.
The automorphism $\tau$ of $D(G)$ therefore permutes the two endvertices of this rung.
Since $\tau$ exchanges the two lifts of every vertex of $G$, it fixes no vertex and must interchange the endvertices. This would make the two lifts of
a vertex of $G$ adjacent in $D(G)$, a contradiction. If $k$ is odd, let $i=(k-1)/2$, so
$k=2i+1$. Then $\sigma(i)=k-i=i+1$ and $\sigma(i+1)=k-(i+1)=i$. Thus, $\sigma$ interchanges
the consecutive rungs $i$ and $i+1$. If $\varepsilon=0$, then $\tau(i,0)=(i+1,0)$,
which makes $(i,0)$ adjacent to its image. If $\varepsilon=1$, then $\tau(i,1)=(i+1,0)$,
so the two distinct neighbors $(i,1)$ and $(i+1,0)$ of $(i,0)$ lie in the same orbit.
This excludes reflections. Therefore $\sigma(i)=i+k$. Since $\tau$ is an involution,
$2k\equiv0\pmod{2n}$, and $k=0$ is impossible because $\sigma$ fixes no rung.
Hence $k=n$.

We view $D(G)$ as the circular ladder $CL_{2n}$. To determine $\varepsilon$, we
decide whether $\tau$ preserves or interchanges the two cycles left after deleting the rungs.
Label these cycles $0$ and $1$. The vertex $(i,j)$ is the endvertex of rung $i$ on cycle $j$.
A rung has endvertices $(i,0)$ and $(i,1)$, and a non-rung edge has endvertices $(i,j)$ and
$(i+1,j)$. In both cases the two coordinate sums have opposite parities, so the parity of
$i+j$ identifies the bipartition class of $(i,j)$. The image $\tau(i,j)=(i+n,j+\varepsilon)$
has coordinate sum $i+j+n+\varepsilon$ modulo two. Since $\tau$ interchanges the bipartition
classes, this sum has parity opposite to that of $i+j$. Hence $n+\varepsilon$ is odd, so
$\varepsilon=0$ for odd $n$ and $\varepsilon=1$ for even $n$.

The quotient of $D(G)$ by $\tau$ is $G$, since each vertex and each edge of $G$
corresponds to the orbit of its two lifts. The endvertices of rungs $0,\ldots,n-1$
give one representative of each vertex orbit and induce an open ladder in $D(G)$.
The two edges joining rung $n-1$ to rung $n$ give the closing edges
$(n-1,j)(0,j+\varepsilon)$ in the quotient, for $j=0,1$. For odd $n$, these edges
close the two paths of non-rung edges separately, giving $CL_n$. For even $n$, they
join the two paths into a single $2n$-cycle on which the endvertices of each rung
are $n$ edges apart, giving $ML_n$.
\end{proof}

\end{document}